\documentclass[11pt,reqno]{amsart}
\usepackage[letterpaper,textwidth=6.22in,textheight=9.16in,centering,headheight=14pt,headsep=18pt]{geometry}
\usepackage[T1]{fontenc}
\usepackage{lmodern}
\usepackage{amssymb,microtype}
\usepackage[hidelinks,bookmarksnumbered]{hyperref}
\hypersetup{pdftitle={Strong-type equivalence for bilinear Hilbert transforms along a parabola and its tangent}}
\newtheorem{theorem}{Theorem}[section]
\newtheorem{lemma}[theorem]{Lemma}
\newtheorem{proposition}[theorem]{Proposition}
\newtheorem{corollary}[theorem]{Corollary}
\numberwithin{equation}{section}
\newcommand{\R}{\mathbb R}
\newcommand{\Z}{\mathbb Z}
\newcommand{\E}{\mathbb E}
\newcommand{\ind}{\mathbf 1}
\newcommand{\Sch}{\mathcal S}
\newcommand{\T}{\mathcal T}
\newcommand{\bb}{\mathfrak b_a}
\newcommand{\pv}{\operatorname{p.v.}}
\newcommand{\supp}{\operatorname{supp}}
\newcommand{\sgn}{\operatorname{sgn}}
\newcommand{\avg}{\operatorname{avg}}
\newcommand{\norm}[1]{\lVert #1\rVert}
\newcommand{\op}[1]{\norm{#1}_{p,q\to r}}
\newcommand{\dd}{\,d}
\newcommand{\arx}[1]{\href{https://arxiv.org/abs/#1}{arXiv:#1}}
\allowdisplaybreaks[2]
\title[Quadratic bilinear Hilbert transforms and their tangents]
{Strong-type equivalence for bilinear Hilbert\\
transforms along a parabola and its tangent}
\author{HONGYU LIU}
\address[H.L.]{CENTER FOR APPLIED MATHEMATICS, TIANJIN UNIVERSITY, WEIJIN ROAD 92, 300072 TIANJIN,CHINA}
\email{liuhongyu\_@tju.edu.cn}
\date{}

\begin{document}
\begin{abstract}
Let $a\in\mathbb R\setminus\{0,-1\}$ and
$b\in\mathbb R\setminus\{0\}$. We prove that the
bilinear Hilbert transform along the quadratic curve
\[
H_{a,b}(f,g)(x)
=\operatorname{p.v.}\int_{\mathbb R}
f(x-t)g(x+at+bt^2)\,\frac{dt}{t}
\]
is bounded from $L^p\times L^q$ to $L^r$ if and
only if the bilinear Hilbert transform
\[
B_a(f,g)(x)
=\operatorname{p.v.}\int_{\mathbb R}
f(x-t)g(x+at)\,\frac{dt}{t}
\]
is bounded between the same spaces, where
$1<p,q<\infty$, $1/2<r<1$, and
$1/p+1/q=1/r$.
\end{abstract}
\maketitle

\section{Introduction and main result}\label{sec:intro}

For Schwartz functions on $\R$ put
\begin{equation}\label{eq:op}
 H_{a,b}(f,g)(x)=\pv\int_{\R} f(x-t)g(x+at+bt^2)\,\frac{dt}{t},
 \qquad B_a=H_{a,0}.
\end{equation}
At the singularity $t=0$, the parabola $(t,at+bt^2)$ has tangent
$(t,at)$.
Dilation shows that any strong-type bound for $H_{a,b}$ passes
to $B_a$. The converse raises a question about cancellation.
Replacing the second argument by its tangent produces a displacement
of size $|b|t^2$, which can exceed the wavelength of the second
input even for small $t$. We show that the strong-type bound for
the single tangent slope suffices.

Throughout the paper the exponents satisfy
\begin{equation}\label{eq:exponents}
 1<p,q<\infty,\qquad \frac12<r<1,\qquad
 \frac1r=\frac1p+\frac1q .
\end{equation}
Write $\op{S}$ for the least constant in the estimate from
$L^p(\R)\times L^q(\R)$ to $L^r(\R)$ on Schwartz inputs, with value
$+\infty$ allowed. Set $\bb=\op{B_a}$ and let $H_{a,b}^{\delta,A}$
denote the integral in \eqref{eq:op} over $\delta<|t|<A$.

\begin{theorem}\label{thm:main}
Let $a\in\R\setminus\{0,-1\}$, $b\in\R\setminus\{0\}$, and assume
\eqref{eq:exponents}. Then
\begin{equation}\label{eq:main}
 \bb\le \op{H_{a,b}}\le C_{a,p,q}(1+\bb).
\end{equation}
If $\bb<\infty$, then also
\begin{equation}\label{eq:hard}
 \sup_{0<\delta<A<\infty}\op{H_{a,b}^{\delta,A}}
 \le C_{a,p,q}(1+\bb).
\end{equation}
The constants are independent of $b$. In this case the truncated
integrals converge in $L^r$ to the bounded extension of $H_{a,b}$
for all $f\in L^p$, $g\in L^q$ as $\delta\downarrow0$ and $A\uparrow\infty$.
\end{theorem}

The supremum in \eqref{eq:hard} is outside the output quasi-norm.
We make no assertion about maximal truncations or almost everywhere
convergence for general inputs.

The classical theorem of Lacey and Thiele \cite[Theorem~1]{LT}
gives the straight-line bound for $r>2/3$. For the mixed quadratic
curve, Lie \cite[Theorem~1.2]{Lie} obtained the same range.
In contrast, for the pure parabola the theorems of Li and Xiao
\cite[Theorems~1 and~2]{LX} give both singular integral and positive
maximal bounds for $r>1/2$.Completing the square shifts the singularity of
the kernel away from the vertex, so these results
do not directly apply to $H_{a,b}$.Theorem 1.1 reduces the boundedness problem for
the quadratic curve to that for the corresponding
straight line, including the range
$1/2<r\leq 2/3$.

For the symmetric line, the strong-type theorem stated by Cao, Yang,
Yuan and Zhao \cite[Theorem~1.1]{CYYZ} covers \eqref{eq:exponents}.
We record its consequence separately to specify the external input.

\begin{corollary}\label{cor:symmetric}
Assuming the symmetric bilinear Hilbert transform theorem of
\cite{CYYZ}, for $b\ne0$ and exponents as in \eqref{eq:exponents},
\[
 \norm{H_{1,b}(f,g)}_r\lesssim_{p,q}\norm f_p\norm g_q .
\]
\end{corollary}
\begin{proof}
The transform in \cite[(1.1)]{CYYZ} is $B_1$. Apply
\eqref{eq:main} with $a=1$.
\end{proof}

\noindent\textbf{The role of cancellation.}
After reducing to $b=1$, write $\gamma(t)=at+t^2$.
We use the exponential change of variables
introduced for this geometry in [5, (1.9)
and \S9.4].
We introduce a reference curve $\beta$ that is
straightened exactly by this change of variables.
As $t\to0$, we have
$\gamma(t)-\beta(t)=O_a(|t|^e)$,
where $e=3$ unless $a=-1/2$, in which case $e=4$.
At the spatial scale $|t|\simeq 2^{-j}$ and
the frequency scale $|\eta|\simeq 2^n$ of $g$,
the resulting perturbation is governed by
$2^{n-ej}$.

For $n<ej$, we estimate the difference between
the two operators. For $n\geq ej$, the original
curve yields decay in $n-ej$.
The corresponding reference terms, however,
present a different problem.
For each fixed $n$, they form a signed sum over
$J\leq j\leq\lfloor n/e\rfloor$.
Estimating each scale separately does not yield
a bound uniform in $n$.
We retain the entire sum and express its inner
cutoff as a function of the separation between
the two input positions.
Local Fourier expansion then reduces these
frequency-dependent truncations to diagonal sums
of a single bounded reference operator.
The randomization argument remains valid in
the quasi-Banach range $r<1$.

Section 2 establishes the two summation estimates
used in the proof.
Section 3 treats the scales away from the origin.
Section 4 treats the reference sums and decomposes
the remaining operator.
Sections 5 and 6 estimate the perturbations and
the high-frequency terms, respectively.
Section 7 proves Theorem 1.1.
\section{Preliminaries and two summation estimates}\label{sec:tools}

We use $\widehat f(\xi)=\int f(x)e^{-ix\xi}\dd x$ and write
$\check m$ for the inverse transform with measure $d\xi/(2\pi)$.
The symbol $\ind_E$ denotes the indicator of $E$, and
$\avg_I h=|I|^{-1}\int_I h$. We suppress fixed Fourier normalization factors in
inequalities. Write $X\lesssim Y$ if $X\le CY$ for a constant
depending only on the fixed exponents, slope and cutoffs, unless
other dependence is indicated. Write $X\asymp Y$ for two-sided
comparability. For finite sequences we use
\[
 \norm{(F_n)}_{p,2}=\Big\|\Big(\sum_n|F_n|^2\Big)^{1/2}\Big\|_p,
 \qquad
 \Big\|\sum_k h_k\Big\|_r^r\le\sum_k\norm{h_k}_r^r .
\]
For $1<s<\infty$, $w\in\Sch(\R)$, $w_R(x)=R^{-1}w(x/R)$ and
arbitrary $R_n>0$ we use
\begin{align}
 \norm{(w_{R_n}*F_n)}_{s,2}&\lesssim_{s,w}\norm{(F_n)}_{s,2},
 \label{eq:fs}\\
 \norm{(P_n f)}_{s,2}&\lesssim_{s,\psi}\norm f_s,\qquad
 \widehat{P_nf}(\xi)=\psi(2^{-n}\xi)\widehat f(\xi),
 \quad \psi\in C_c^\infty(\R\setminus\{0\}).
 \label{eq:lp}
\end{align}
Indeed, $|w_R*F|\lesssim_w MF$ for the Hardy--Littlewood maximal
operator $M$, by summation over concentric annuli. Thus
\eqref{eq:fs} follows from the Fefferman--Stein inequality with
sequence exponent two. For \eqref{eq:lp} the inverse transform of
$\psi$ is Schwartz and has mean zero. See
\cite[Theorems 5.6.6 and 6.1.2]{G}.

\subsection{Positive averages}
The first lemma allows us to estimate the mass of each output on a
spatial cell before summing in scale.

\begin{lemma}\label{lem:mass}
Let $h_I\ge0$ be supported on intervals $I$ of a single dyadic grid.
Set $a_I=|I|^{-1}\int_I h_I$, $H=\sum_I h_I$ and
$P=\sum_I a_I\ind_I$. Then $\norm H_r^r\le2\norm P_r^r$ for $0<r<1$.
\end{lemma}
\begin{proof}
Combine repeated intervals and consider a finite family. Given
$\alpha>0$, retain $I$ when $\sum_{K\supseteq I}a_K\le\alpha$.
All discarded intervals lie in $\{P>\alpha\}$. The retained intervals
through any point form a chain with coefficient sum at most $\alpha$.
Consequently
\[
 \int\min(H,\alpha)\le\sum_{I\ {\rm retained}} a_I|I|
   +\alpha|\{P>\alpha\}|\le2\int\min(P,\alpha).
\]
Integrate against $\alpha^{r-2}\dd\alpha$ and use Tonelli's theorem
and $\int_0^\infty\min(u,\alpha)\alpha^{r-2}\dd\alpha
=u^r/[r(1-r)]$. Monotone convergence removes the finiteness assumption.
\end{proof}

\begin{lemma}[Transversal averages]\label{lem:avg}
Let $s_n$ be dyadic lengths, possibly repeated, and let
$(\Omega,\mu)$ be a probability space. Suppose that on
$|t|\le C_0s_n$ the jointly measurable functions $\Gamma_{n,\omega}(t)$
satisfy $|\Gamma_{n,\omega}(t)|\le C_1s_n$. Suppose also that
$t\mapsto t+\Gamma_{n,\omega}(t)$ has at most $M_0$ pieces on each
of which it is $C^1$, monotone, and has derivative of modulus at
least $c_0>0$. For inputs independent of $\omega$ set
\[
 A_n(x)=\frac1{s_n}\int_\Omega\int_{|t|\le C_0s_n}
 |F_n(x-t)G_n(x+\Gamma_{n,\omega}(t))|\dd t\dd\mu(\omega).
\]
Then
\begin{equation}\label{eq:avg}
 \Big\|\sum_n A_n\Big\|_r\lesssim
 \norm{(F_n)}_{p,2}\norm{(G_n)}_{q,2},
\end{equation}
with constant depending only on $p,q,C_0,C_1,M_0,c_0$.
\end{lemma}
\begin{proof}
On a dyadic interval $I$ of length $s_n$, fix $\omega$ and put
$y=x-t$, $z=x+\Gamma_{n,\omega}(t)$. The absolute Jacobian is
$|1+\Gamma_{n,\omega}'(t)|$. Since $z-y=t+\Gamma_{n,\omega}(t)$
determines $t$ on each piece, the multiplicity is at most $M_0$.
Both $y,z$ lie in a fixed dilate $I^*$ of $I$. Integrating the
resulting mass bound in $\omega$ gives, for $x\in I$,
\[
 \avg_I A_n\le\frac{M_0}{c_0s_n^2}
 \int_{I^*}|F_n|\int_{I^*}|G_n|
 \lesssim (w_{s_n}*|F_n|)(x)(w_{s_n}*|G_n|)(x).
\]
Here $w$ is a nonnegative smooth compactly supported function at
least one on a sufficiently large fixed interval. For each $I\in\mathcal D$, set
\[
h_I=\mathbf{1}_I\sum_{n:s_n=|I|}A_n.
\]
Applying Lemma 2.1 to the family $(h_I)_{I\in\mathcal D}$,
we obtain
\begin{align*}
\left\|\sum_n A_n\right\|_r
&\lesssim
\left\|
\sum_n\sum_{\substack{I\in\mathcal D\\ |I|=s_n}}
(\operatorname{avg}_I A_n)\mathbf{1}_I
\right\|_r\\
&\lesssim
\left\|
\sum_n (w_{s_n}*|F_n|)(w_{s_n}*|G_n|)
\right\|_r\\
&\le
\left\|(w_{s_n}*|F_n|)_n\right\|_{p,2}
\left\|(w_{s_n}*|G_n|)_n\right\|_{q,2}\\
&\lesssim
\|(F_n)\|_{p,2}\|(G_n)\|_{q,2},
\end{align*}
where we used Cauchy--Schwarz, H\"older's inequality,
and (2.1) in the last two steps.
\end{proof}

\subsection{Diagonal sums and smooth truncations}

In this subsection, we establish diagonal sum estimates
and their extensions to smooth truncations.
These estimates will be used to control the reference-curve
terms with frequency-dependent truncation scales.

\begin{lemma}\label{lem:diag}
Let $S:L^p\times L^q\to L^r$ be a bounded bilinear
operator. For any sequences $(F_n)_n$ in $L^p$
and $(G_n)_n$ in $L^q$ satisfying
\[
\norm{(F_n)}_{p,2}<\infty,
\qquad
\norm{(G_n)}_{q,2}<\infty,
\]
we have
\begin{equation}\label{eq:diag}
\Big\|\sum_n S(F_n,G_n)\Big\|_r
\lesssim
\op S\norm{(F_n)}_{p,2}\norm{(G_n)}_{q,2}.
\end{equation}

Moreover, let $g\in L^q$ and let $(h_n)_n$ be a
sequence of measurable functions satisfying
\[
\sum_n |h_n(x)|^2\le 1
\quad\text{for a.e. }x\in\mathbb R.
\]
Then
\begin{equation}\label{eq:out}
\Big\|\sum_n h_n S(F_n,g)\Big\|_r
\lesssim
\op S\norm{(F_n)}_{p,2}\norm{g}_q.
\end{equation}
\end{lemma}
\begin{proof}
Let $\varepsilon_n$ be independent uniform signs. For a multilinear
polynomial $P$ in the signs of degree at most two,
$\norm P_{L^4}\le3\norm P_{L^2}$.
Indeed, writing $P=U+\varepsilon_m V$ in the last sign gives
$\norm P_4^2\le\norm U_4^2+3\norm V_4^2$ by expansion and
Cauchy--Schwarz. Induction bounds $\norm P_4^2$ by
$\sum_A 3^{|A|}|c_A|^2$ for the coefficients of
$\prod_{j\in A}\varepsilon_j$. Orthogonality gives the assertion.
By log convexity with weight $r/(4-r)$ on $L^r_\varepsilon$,
\begin{equation}\label{eq:mom}
 |\E P|^r\le\norm P_{L^2}^r
 \le 3^{4-2r}\E |P|^r .
\end{equation}
Set
\[
P=S(\sum_n\varepsilon_nF_n,\sum_n\varepsilon_nG_n)(x).
\]
By independence,
\[
\mathbb EP=\sum_n S(F_n,G_n)(x).
\]
Using (2.6), H\"older's inequality and Khintchine's
inequality, we obtain
\begin{align*}
\left\|\sum_n S(F_n,G_n)\right\|_r^r
&\lesssim \mathbb E\|S(\sum_n\varepsilon_nF_n,\sum_n\varepsilon_nG_n)\|_r^r\\
&\le \|S\|_{p,q\to r}^r
\mathbb E\bigl(
\|\sum_n\varepsilon_nF_n\|_p^r\|\sum_n\varepsilon_nG_n\|_q^r
\bigr)\\
&\le \|S\|_{p,q\to r}^r
\bigl(\mathbb E\|\sum_n\varepsilon_nF_n\|_p^p\bigr)^{r/p}
\bigl(\mathbb E\|\sum_n\varepsilon_nG_n\|_q^q\bigr)^{r/q}\\
&\lesssim \|S\|_{p,q\to r}^r
\|(F_n)\|_{p,2}^r\|(G_n)\|_{q,2}^r.
\end{align*}
This proves (2.4).
For (2.5), Cauchy--Schwarz and orthogonality give
\begin{align*}
\left|\sum_n h_n(x)S(F_n,g)(x)\right|^r
&\le
\left(\sum_n|S(F_n,g)(x)|^2\right)^{r/2}\\
&=
\bigl(\mathbb E|S(\sum_n\varepsilon_nF_n,g)(x)|^2\bigr)^{r/2}\\
&\lesssim
\mathbb E|S(\sum_n\varepsilon_nF_n,g)(x)|^r,
\end{align*}
where the last inequality follows from (2.6).
Consequently,
\begin{align*}
\left\|\sum_n h_n S(F_n,g)\right\|_r^r
&\lesssim
\|S\|_{p,q\to r}^r\|g\|_q^r
\mathbb E\|\sum_n\varepsilon_nF_n\|_p^r\\
&\le
\|S\|_{p,q\to r}^r\|g\|_q^r
\bigl(\mathbb E\|\sum_n\varepsilon_nF_n\|_p^p\bigr)^{r/p}\\
&\lesssim
\|S\|_{p,q\to r}^r\|g\|_q^r
\|(F_n)\|_{p,2}^r.
\end{align*}
\end{proof}

For a function $\alpha$ smooth near zero and a kernel $K$ locally
integrable off zero with $tK(t)$ smooth near zero, write
\[
 S[w](f,g)(x)=\pv\int f(x-t)g(x+\alpha(t))w(t)K(t)\dd t,
 \qquad S=S[1].
\]
We assume $\alpha$ measurable on the support of $K$ and begin with
smooth compactly supported inputs. Only the behavior of $\alpha$
on that support is relevant.

\begin{lemma}[Smooth truncations]\label{lem:cut}
Assume $\op S<\infty$. Let $R_n>0$ be arbitrary constants and let
$\varphi_n,\varphi$ be smooth functions supported on $[-D,D]$
with uniformly bounded $C^4$ norms. Then
\begin{align}
 \Big\|\sum_n S\Big[\varphi_n\Big(\frac{t+\alpha(t)}{R_n}\Big)\Big]
       (F_n,G_n)\Big\|_r
 &\lesssim \op S\norm{(F_n)}_{p,2}\norm{(G_n)}_{q,2},\label{eq:sep}\\
 \norm{S[\varphi(t/R)](f,g)}_r
 &\lesssim \op S\norm f_p\norm g_q\qquad(R>0).\label{eq:fixed}
\end{align}
The constants depend only on $p,q,D$ and the indicated smoothness
bounds.
\end{lemma}
\begin{proof}
Take $w\in C_c^\infty((-1,1))$ with $\sum_{m\in\Z}w(u-m)=1$.
For \eqref{eq:sep}, partition both $y=x-t$ and $z=x+\alpha(t)$
using the coordinates
\[
 u=y/R_n-m,\qquad v=z/R_n-m-h,\qquad m,h\in\Z .
\]
On the support of $w(u)w(v)\varphi_n(h+v-u)$ one has $|h|\le D+2$.
On $[-1,1]^2$ write
\[
 \varphi_n(h+v-u)=\sum_{k,l\in\Z} c_{n,h,k,l}
     e^{\pi i(ku+lv)/2},\qquad
 |c_{n,h,k,l}|\lesssim(1+|k|+|l|)^{-4}.
\]
For this expansion multiply by a fixed smooth cutoff equal to one
on the square and supported in $(-2,2)^2$, then periodize with
period four. Four integrations by parts in the larger frequency
give the displayed bound.

For fixed $h,k,l$, define
\begin{align*}
F_{n,m,k}(y)
&=w(y/R_n-m)e^{\pi ik(y/R_n-m)/2}F_n(y),\\
G_{n,m+h,l}(z)
&=w(z/R_n-m-h)e^{\pi il(z/R_n-m-h)/2}G_n(z).
\end{align*}
Then
\[
\sum_n S\left[\varphi_n
\left(\frac{t+\alpha(t)}{R_n}\right)\right](F_n,G_n)
=
\sum_{\substack{h\in\mathbb Z\\ |h|\le D+2}}
\sum_{k,l\in\mathbb Z}
\sum_{n,m}
S(c_{n,h,k,l}F_{n,m,k},G_{n,m+h,l}).
\]
By the bounded overlap of the windows and (2.4),
\begin{align*}
&\left\|\sum_{n,m}
S(c_{n,h,k,l}F_{n,m,k},G_{n,m+h,l})
\right\|_r\\
&\quad\lesssim
\|S\|_{p,q\to r}
\|(c_{n,h,k,l}F_{n,m,k})_{n,m}\|_{p,2}
\|(G_{n,m+h,l})_{n,m}\|_{q,2}\\
&\quad\lesssim
(1+|k|+|l|)^{-4}
\|S\|_{p,q\to r}
\|(F_n)\|_{p,2}\|(G_n)\|_{q,2}.
\end{align*}
Since
\[
\sum_{k,l\in\mathbb Z}(1+|k|+|l|)^{-4r}<\infty
\qquad (r>1/2),
\]
the $r$-triangle inequality yields (2.7).
For (2.8), partition the input variable $y=x-t$ and
the output variable $x$ using the coordinates
\[
u=y/R-m,\qquad
v=x/R-m-h,\qquad m,h\in\mathbb Z.
\]
Then $t/R=h+v-u$. As above, on $[-1,1]^2$ write
\[
\varphi(h+v-u)
=\sum_{k,l\in\mathbb Z}c_{h,k,l}e^{\pi i(ku+lv)/2},
\qquad
|c_{h,k,l}|\lesssim(1+|k|+|l|)^{-4}.
\]
For fixed $h,k,l$, define
\[
\begin{aligned}
F_{m,k}(y)
&=w(y/R-m)e^{\pi ik(y/R-m)/2}f(y),\\
b_{m+h,l}(x)
&=w(x/R-m-h)e^{\pi il(x/R-m-h)/2}.
\end{aligned}
\]
Then
\[
S[\varphi(t/R)](f,g)
=
\sum_{\substack{h\in\mathbb Z\\ |h|\leq D+2}}
\sum_{k,l\in\mathbb Z}c_{h,k,l}
\sum_m b_{m+h,l}S(F_{m,k},g).
\]
By the bounded overlap of the windows,
\[
\sum_m|b_{m+h,l}(x)|^2\lesssim 1,
\qquad
\|(F_{m,k})_m\|_{p,2}\lesssim\|f\|_p.
\]
Applying (2.5), we obtain
\[
\begin{aligned}
\left\|
\sum_m b_{m+h,l}S(F_{m,k},g)
\right\|_r
&\lesssim
\|S\|_{p,q\to r}\|(F_{m,k})_m\|_{p,2}\|g\|_q\\
&\lesssim
\|S\|_{p,q\to r}\|f\|_p\|g\|_q.
\end{aligned}
\]
The coefficient bound and the $r$-triangle inequality
then yield (2.8).
\end{proof}

In the applications $K$ is either $1/t$ or a compactly supported
smooth cutoff times $1/t$. For Schwartz inputs the extensions
agree with the integral formulas by smooth spatial cutoff of both
inputs. For fixed $x$ the spatial cutoffs are eventually one near the
singularity, and $|f(x-t)|\norm g_\infty/|t|$ controls the tail.

\section{Reduction to small scales}\label{sec:reduction}

Let $D_\ell f(x)=f(\ell x)$ for $\ell\ne0$.
The change of variables $t=\ell u$ gives
\begin{equation}\label{eq:scale}
 D_\ell H_{a,b}^{\delta,A}(f,g)
 =\sgn(\ell) H_{a,\ell b}^{\delta/|\ell|,A/|\ell|}
       (D_\ell f,D_\ell g).
\end{equation}
The same identity holds for principal values. By \eqref{eq:exponents}
we may take $b=1$ for the forward estimate. Set $\gamma(t)=at+t^2$.

Fix an even $\chi\in C_c^\infty(\R)$ with $0\le\chi\le1$, equal to
one on $[-1,1]$ and supported in $[-2,2]$. Put
\[
 s_j=2^{-j},\qquad \rho(u)=\frac{\chi(u)-\chi(2u)}{u},\qquad
 \rho_j(t)=s_j^{-1}\rho(t/s_j).
\]
Thus $\rho$ is smooth, odd, and supported where $1/2\le |u|\le2$.
For a curve $\alpha$ defined on the relevant support let
\[
 T_j^\alpha(f,g)(x)=\int f(x-t)g(x+\alpha(t))\rho_j(t)\dd t.
\]
We use the identity
\begin{equation}\label{eq:tel}
 \sum_{j=L}^U\rho_j(t)=\frac{\chi(t/s_L)-\chi(t/s_{U+1})}{t}
 \qquad(L\le U).
\end{equation}
In particular,
\[
 \sum_{j\in\Z}\rho_j(t)=\frac1t,\qquad t\ne0.
\]

\begin{proposition}\label{prop:outer}
For each fixed integer $J$,
\[
 \sup_{L\le U<J}\Big\|\sum_{j=L}^U T_j^\gamma(f,g)\Big\|_r
 \lesssim_{a,p,q,J}\norm f_p\norm g_q .
\]
The same bound holds for a single integral at $j<J$ with any
kernel dominated by $s_j^{-1}\ind_{\{|t|\le 2s_j\}}$.
\end{proposition}
\begin{proof}
Let $s=t+a/2$, $F(y)=f(y+a/2)$ and $G(y)=g(y-a^2/4)$.
Then the product in the integral is $F(x-s)G(x+s^2)$.
Applying \cite[Theorems~1 and~2]{LX} with $P(s)=-s^2$,
we obtain the required bounds for $H_{0,1}$ and
\[
 M_{\rm par}(F,G)(x)
 =\sup_{h>0}\frac1{2h}\int_{-h}^h
 |F(x-s)G(x+s^2)|\dd s.
\]
The absolute value of the single integral is bounded
pointwise by $(4+|a|/s_j)M_{\rm par}(F,G)$.
This proves the second assertion and handles the finitely
many scales with $s_J<s_j<2(1+|a|)$.

On the remaining scales, the mean value theorem gives
\[
 |\rho_j(s-a/2)-\rho_j(s)|
 \lesssim_a s_j^{-2}\ind_{\{|s|\le4s_j\}}.
\]
The sum of the corresponding error terms is bounded
pointwise by a constant multiple of $M_{\rm par}(F,G)$,
since $\sum_{s_j\ge2(1+|a|)}s_j^{-1}<\infty$.
For the unshifted kernels, use \eqref{eq:tel} and apply
\eqref{eq:fixed} twice to $H_{0,1}$.
Translation preserves both input norms.
Combining these estimates by the subadditivity of the
$r$th power of the $L^r$ quasi-norm proves the first assertion.
\end{proof}

We henceforth assume $\bb<\infty$.
By Proposition~\ref{prop:outer}, it remains to show that,
for a sufficiently large $J=J(a)\ge1$,
\begin{equation}\label{eq:goal}
 \sup_{U\ge J}\Big\|\sum_{j=J}^U T_j^\gamma(f,g)\Big\|_r
 \lesssim (1+\bb)\norm f_p\norm g_q.
\end{equation}
All subsequent lower bounds on $J$ depend only on $a$ and the
fixed cutoffs.

\section{The reference curve and the signed decomposition}\label{sec:reference}

In this section, we construct a reference curve that has
high-order contact with $\gamma$ at the origin and can be
straightened by a change of variables.
We then decompose the small-scale part of the original
operator and estimate the reference-curve terms.

\subsection{Order of contact}
Motivated by the exponential change of variables in
\cite[(9.5)--(9.7)]{Lie}, set
\begin{equation}\label{eq:beta}
 c=-\frac{2}{a(1+a)},\qquad
 \beta(t)=c^{-1}\log(1+a-ae^{-ct}),\qquad
 D(t)=\gamma(t)-\beta(t).
\end{equation}
Here $\beta$ is defined in a neighborhood of zero. Define
\[
 e=\begin{cases}
 3,&a\ne-1/2,\\
 4,&a=-1/2,
 \end{cases}
 \qquad
 \gamma_\vartheta=\beta+\vartheta D,
 \quad 0\le\vartheta\le1.
\]

\begin{lemma}\label{lem:contact}
The order of vanishing of $D$ at zero is $e$. For $j\ge J$,
$|u|\le2$ and $k\ge0$,
\begin{equation}\label{eq:contact}
 |\partial_u^k D(s_ju)|\lesssim_{a,k}s_j^e .
\end{equation}
We can choose $J$ so that, for $|t|\le 8s_J$ and every $\vartheta$,
\begin{equation}\label{eq:trans}
 |\gamma_\vartheta'(t)-a|\le\tfrac1{10}\min(|a|,|1+a|),
 \qquad |t|+|\gamma_\vartheta(t)|<\tfrac12 .
\end{equation}
\end{lemma}
\begin{proof}
The argument of the logarithm equals one at zero. Expanding gives
\[
 e^{c\gamma(t)}-e^{c\beta(t)}
 =\big(c+c^2(a^2+a)/2\big)t^2+
   \big(c^2a+c^3(a^3-a)/6\big)t^3+O_a(t^4).
\]
The quadratic coefficient vanishes. Dividing the leading term by
$c$ yields $D(t)=-2(2a+1)t^3/(3a(1+a))+O_a(t^4)$.
For $a=-1/2$ one has
$\beta(t)=-t/2+\frac18\log\cosh(4t)$, whence
$D(t)=\frac83 t^4+O(t^6)$. Now write $D(t)=t^e d_0(t)$ with $d_0$
smooth. This gives \eqref{eq:contact}, and \eqref{eq:trans}
follows from $\beta'(0)=\gamma'(0)=a$.
\end{proof}

\subsection{Straightening the reference operator}
Define
\[
 S_\beta(f,g)(x)=\pv\int f(x-t)g(x+\beta(t))
                  \chi(t/s_J)\,\frac{dt}{t}.
\]

\begin{proposition}\label{prop:reference}
Assume that $\bb<\infty$.
Then the reference operator $S_\beta$ extends to
a bounded bilinear operator from $L^p\times L^q$
to $L^r$, with
\[
    \op{S_\beta}\lesssim 1+\bb.
\]
\end{proposition}
\begin{proof}
Fix $I_k=[k,k+1)$ and let
$\Phi_k(x)=(e^{c(x-k)}-1)/c$.
On $3I_k$ its derivative is bounded above and below by
positive constants depending only on $a$.
Here all interval dilations are concentric.

Choose $\zeta_k\in C_c^\infty(\operatorname{int}(3I_k))$
with $0\le\zeta_k\le1$ and $\zeta_k=1$ on $2I_k$.
Define
\[
 F=(f\zeta_k)\circ\Phi_k^{-1},
 \qquad
 G=(g\zeta_k)\circ\Phi_k^{-1}
\]
on $\Phi_k(3I_k)$, and extend both by zero.
By \eqref{eq:trans}, the cutoff does not affect the
integral on $I_k$.

For $X=\Phi_k(x)$ put $T=\Phi_k(x)-\Phi_k(x-t)$.
The identity $e^{c\beta(t)}=1+a-ae^{-ct}$ gives
\begin{equation}\label{eq:straight}
 \Phi_k(x-t)=X-T,\qquad \Phi_k(x+\beta(t))=X+aT .
\end{equation}
Moreover,
\[
 T=e^{c(x-k)}(1-e^{-ct})/c,\qquad
 \frac{dt}{t}=\frac{e^{ct}-1}{ct}\frac{dT}{T}.
\]
The change is increasing and $|T|\asymp_a|t|$ on $|t|\le2s_J$.
The ratio $T(\delta)/|T(-\delta)|=e^{-c\delta}$ tends to one.
Thus the change in the constant term of the principal value is
a logarithm tending to zero. The remaining integrand is locally
integrable after subtraction at zero.

Extend the transformed kernel by zero outside the image of
$[-2s_J,2s_J]$. Subtracting the kernel $\chi(T/s_J)/T$,
we obtain the error kernel
\[
 K_X(T)=
 \frac{\chi(t/s_J)}{T}\frac{e^{ct}-1}{ct}
 -\frac{\chi(T/s_J)}{T},
\]
where the first term is extended by zero as above. Then
\begin{equation}\label{eq:error}
 |K_X(T)|\lesssim_a s_J^{-1}
 \ind_{\{|T|\le C_as_J\}}.
\end{equation}
Indeed, for some sufficiently small $c_a>0$, both cutoffs
equal one when $|T|\le c_as_J$, so the difference is
$O_a(|t|/|T|)=O_a(1)$. Elsewhere in the union of the
supports, $|T|\gtrsim_a s_J$.

By \eqref{eq:error}, the error term is bounded pointwise by
\[
 \frac{C_a}{s_J}\int_{|T|\le C_as_J}
 |F(X-T)G(X+aT)|\,\dd T.
\]
Apply \eqref{eq:fixed} to $B_a$ for the principal term
and Lemma~\ref{lem:avg} to the error term, with one index
and displacement $aT$. The latter Jacobian has modulus
$|1+a|$. Changing back to $x$ gives
\[
 \norm{S_\beta(f,g)}_{L^r(I_k)}
 \lesssim (1+\bb)\norm f_{L^p(3I_k)}\norm g_{L^q(3I_k)}.
\]
Sum the $r$th powers in $k$ using H\"older with exponents
$p/r,q/r$ and the bounded overlap of $3I_k$.
\end{proof}

\begin{proposition}\label{prop:prefix}
Let $(F_n)_n$ and $(G_n)_n$ be sequences in $L^p$
and $L^q$, respectively. Then, for any sequence
of integers $(M_n)_n$ with $M_n\ge J$, we have
\begin{equation}\label{eq:prefix}
\Big\|\sum_n\sum_{j=J}^{M_n}T_j^\beta(F_n,G_n)\Big\|_r
\lesssim (1+\bb)\norm{(F_n)}_{p,2}\norm{(G_n)}_{q,2}.
\end{equation}
The implicit constant is independent of the choice of $(M_n)_n$.
\end{proposition}
\begin{proof}
Write $R_n=s_{M_n+1}\le s_J/2$. Since $\chi(t/s_J)=1$ on
the support of $\chi(t/R_n)$, \eqref{eq:tel} gives
\[
 \sum_{j=J}^{M_n} T_j^\beta
     = S_\beta-S_\beta[\chi(t/R_n)].
\]
By \eqref{eq:trans}, the map $b_0(t)=t+\beta(t)$ is a
diffeomorphism from $(-8s_J,8s_J)$ onto its image.
On this image rescaled by $R_n^{-1}$, define
\[
 \varphi_n(v)=\chi\big(b_0^{-1}(R_nv)/R_n\big)
\]
and extend by zero. Its support corresponds to
$|t|\le2R_n\le s_J$ and lies in a fixed bounded interval,
since $|b_0(t)|\lesssim_a |t|$.

The extension is smooth, and the $m$th derivative of
the inner function is
\[
 R_n^{m-1}(b_0^{-1})^{(m)}(R_nv),
\]
which is uniformly bounded on the support for each
$m\ge1$. In particular, the functions $\varphi_n$
have uniformly bounded $C^4$ norms.

On the support of the reference kernel,
\[
 \chi(t/R_n)=\varphi_n((t+\beta(t))/R_n).
\]
Applying \eqref{eq:diag} to the first term and
\eqref{eq:sep} to the second, together with
Proposition~\ref{prop:reference}, proves \eqref{eq:prefix}.
\end{proof}

\subsection{A decomposition with two frequency thresholds}
Take $\phi\in C_c^\infty(\{v:1/4<|v|<4\})$ with
$\sum_{n\in\Z}\phi(2^{-n}v)=1$ for $v\ne0$.
Take $\psi_a\in C_c^\infty(\R\setminus\{0\})$ equal to one on
$|a|/8\le |u|\le 8|a|$. Put
\[
 \widehat g_n(\eta)=\phi(2^{-n}\eta)\widehat g(\eta),\qquad
 \widehat f_n(\xi)=\psi_a(2^{-n}\xi)\widehat f(\xi),\qquad
 E_j=T_j^\gamma-T_j^\beta .
\]
All projections act in the original coordinate. Fix $U\ge J$.
The sums below run over $J\le j\le U$.
\begin{equation}\label{eq:six}
\begin{gathered}
 \sum_j T_j^\gamma(f,g)
 =\T_1+\T_2+\T_3+\T_4+\T_5-\T_6,\\[3pt]
\begin{aligned}
 \T_1&=\sum_j T_j^\beta(f,g),&
 \T_2&=\sum_j\sum_{n\le j} E_j(f,g_n),\\
 \T_3&=\sum_j\sum_{n>j} E_j(f-f_n,g_n),&
 \T_4&=\sum_j\sum_{j<n<ej} E_j(f_n,g_n),\\
 \T_5&=\sum_j\sum_{n\ge ej}T_j^\gamma(f_n,g_n),&
 \T_6&=\sum_j\sum_{n\ge ej}T_j^\beta(f_n,g_n).
\end{aligned}\end{gathered}
\end{equation}
This decomposition follows by writing
$T_j^\gamma=T_j^\beta+E_j$, decomposing the second input,
and splitting $f=(f-f_n)+f_n$ for $n>j$.

For finite frequency sums $|n|\le N$, the right-hand side
of \eqref{eq:six} contains the additional remainder
\[
 \sum_j E_j\Big(f,g-\sum_{|n|\le N}g_n\Big).
\]
For Schwartz inputs and fixed $U$, this remainder tends
uniformly to zero, since
\[
 \sum_n\norm{g_n}_\infty\lesssim\norm{\widehat g}_1,
 \qquad
 \norm{\rho_j}_1=\norm\rho_1.
\]
Moreover, $\sup_n\norm{f_n}_\infty\lesssim_a\norm f_\infty$,
so each separated sum converges absolutely.
The estimates below are uniform in $N$, and Fatou's
lemma removes the finite frequency restriction.

For the first term use \eqref{eq:prefix} with one index. For the
last term we have
\[
 \T_6=\sum_{n\ge eJ}\sum_{j=J}^{\min(U,\lfloor n/e\rfloor)}
                T_j^\beta(f_n,g_n).
\]
Keeping the signs in the inner sum, \eqref{eq:prefix} and
\eqref{eq:lp} yield
\begin{equation}\label{eq:signed}
 \norm{\T_1}_r+\norm{\T_6}_r\lesssim(1+\bb)\norm f_p\norm g_q .
\end{equation}

\section{Estimates for the perturbations}\label{sec:perturb}

Having estimated the reference-curve terms $T_1$ and $T_6$,
we now turn to the perturbation terms.
The estimates for $T_2$ and $T_4$ exploit the high-order
contact of the two curves, while the estimate for $T_3$
also relies on nonstationary phase.

\begin{proposition}\label{prop:perturb}
Let $T_2$, $T_3$ and $T_4$ be the perturbation terms
in the preceding decomposition. Then, for every
integer $U\ge J$, we have
\[
\norm{T_2}_r+\norm{T_3}_r+\norm{T_4}_r
\lesssim \norm f_p\norm g_q.
\]
The implicit constant is independent of $U$, $f$ and $g$.
\end{proposition}
\begin{proof}
\emph{The two terms below the contact threshold.}
Let $G_n=2^{-n}g_n'$. Its normalized symbol $iv\phi(v)$ satisfies
the hypotheses of \eqref{eq:lp}. We have
\begin{equation}\label{eq:ftc}
 E_j(F,g_n)(x)=2^n\int_0^1\int
 F(x-t)G_n(x+\gamma_\vartheta(t))D(t)\rho_j(t)\dd t\dd\vartheta .
\end{equation}
The product $|D(t)\rho_j(t)|$ is bounded by a constant times
$s_j^{e-1}\ind_{\{|t|\le2s_j\}}$. By \eqref{eq:trans} the maps
$t+\gamma_\vartheta(t)$ have derivative of modulus at least
$0.9|1+a|$ and $|\gamma_\vartheta(t)|\lesssim_a |t|$.
Applying Lemma~\ref{lem:avg} with $\vartheta$ as the averaging 
parameter and using \eqref{eq:lp}, we obtain
\[
 \|E_j(f,g_n)\|_r
 \lesssim 2^{n-ej}\|f\|_p\|g\|_q.
\]
By $r$-subadditivity, the estimate for $\mathcal T_2$ follows from
\[
 \sum_{j\ge J}\sum_{n\le j}2^{r(n-ej)}
 =\frac{2^{-(e-1)rJ}}
 {(1-2^{-r})(1-2^{-(e-1)r})}.
\]
For $\T_4$ first fix $h=ej-n\ge1$. The map $j\mapsto ej-h$ is
injective. Thus \eqref{eq:avg} and \eqref{eq:lp} give
\[
 \Big\|\sum_{\substack{J\le j\le U\\ n=ej-h>j}}
         |E_j(f_n,g_n)|\Big\|_r
 \lesssim 2^{-h}\norm{(f_n)}_{p,2}\norm{(G_n)}_{q,2}
 \lesssim 2^{-h}\norm f_p\norm g_q.
\]
Now sum the $r$th powers over $h$. This includes the range
$3j\le n<4j$ when $a=-1/2$.

\smallskip
\emph{Separated frequencies.}
For $\T_3$ set $L=2^{n-j}\ge2$, $\Delta=2^{n-ej}$ and
$(\xi,\eta)=2^n(u,v)$. By Fourier inversion the multiplier acting
on $(f,g)$ for a single pair $(j,n)$, in these normalized variables,
is
\[
 m_{j,n}(u,v)=(1-\psi_a(u))\phi(v)
       \int \rho(w)\big(e^{iL\varphi_1(w)}-e^{iL\varphi_0(w)}\big)\dd w ,
 \qquad
 \varphi_\vartheta(w)=-uw+v s_j^{-1}\gamma_\vartheta(s_jw).
\]
On the support of $(1-\psi_a(u))\phi(v)$ and its derivatives,
either $|u|\le |a|/8$ or $|u|\ge 8|a|$.
In the first case
$|-u+v\gamma_\vartheta'(s_jw)|\ge |a|/10$,
and in the second it is at least $9|u|/20$, by \eqref{eq:trans}.Thus
\begin{equation}\label{eq:nonstat}
 |\partial_w\varphi_\vartheta|\gtrsim_a 1+|u|
 \quad\text{on }\supp\rho.
\end{equation}

For every $\Delta>0$ we use
\[
 e^{iL\varphi_1}-e^{iL\varphi_0}
 =i2^nvD(s_jw)\int_0^1e^{iL\varphi_\vartheta}\dd\vartheta .
\]
By \eqref{eq:contact} every fixed $w$ derivative of the prefactor
is $O_a(\Delta)$. Differentiating first in $u,v$ costs at most
one factor $L$ per derivative, since $w$ and
$s_j^{-1}\gamma_\vartheta(s_jw)$ have uniformly bounded derivatives
of every fixed order on the support. All $w$-derivatives of the phase of order at least two
are uniformly bounded there. Hence, by \eqref{eq:nonstat},
every fixed-order $w$-derivative of
$1/\partial_w\varphi_\vartheta$ is
$O_a((1+|u|)^{-1})$.
Integrating by parts $N$ times using the transpose of
$(iL\partial_w\varphi_\vartheta)^{-1}\partial_w$ gives, for
$0\le k,l\le4$,
\begin{equation}\label{eq:symbol}
 |\partial_u^k\partial_v^l m_{j,n}|
 \lesssim_{a,N}\ind_{\{1/4\le|v|\le4\}}
  \Delta L^{k+l-N}(1+|u|)^{-N}.
\end{equation}
In particular all these derivatives have $L^1$ norm
$O_{a,M}(\Delta L^{-M})$ with $N=M+12$, for any integer $M\ge2$.

The original convolution kernel is
$K_{j,n}(y,z)=2^{2n}\check m_{j,n}(2^ny,2^nz)$.
Using \eqref{eq:symbol} for the unmixed and mixed derivatives
through $(4,4)$ in Fourier inversion yields
\[
 |K_{j,n}(y,z)|\lesssim_{a,M}
 \Delta L^{-M}2^{2n}(1+2^n|y|)^{-4}(1+2^n|z|)^{-4}.
\]
The product bound for the kernel yields two separate convolutions
with uniformly bounded $L^1$ kernel norms.
Young's inequality in each slot and H\"older's inequality
applied to the $r$th powers give
\[
 \|E_j(f-f_n,g_n)\|_r
 \lesssim_{a,M}\Delta L^{-M}\|f\|_p\|g\|_q.
\]
Since
\[
 \Delta L^{-M}
 =2^{-(e-1)j}2^{-(M-1)(n-j)},
\]
the desired estimate for $\mathcal T_3$ follows by
$r$-subadditivity and summation over $j\ge J$ and $n>j$.
\end{proof}

\section{High-frequency oscillatory estimates}\label{sec:osc}

The frequency localization in $\T_5$ is given by a product
of two cutoffs, with no lower bound on $|\xi-a\eta|$.
The single-scale calculation below follows the phase analysis of
\cite[\S3, in particular (3.5)--(3.13)]{Lie}.
Unlike the multiplier in \cite[(3.4)]{Lie}, our multiplier
does not localize the frequency difference to an annulus.
We establish the corresponding oscillatory estimate and then
pass to spatially localized inputs.

\begin{proposition}\label{prop:single}
Let $j\ge J$, $n=ej+d$ with $d\ge0$. Then
\begin{equation}\label{eq:single}
 \norm{T_j^\gamma(f_n,g_n)}_1
 \lesssim_a 2^{-\sigma_a d}\norm{f_n}_2\norm{g_n}_2,\qquad
 \sigma_a=\begin{cases}1/6,&a\ne-1/2,\\1/10,&a=-1/2.\end{cases}
\end{equation}
\end{proposition}

\subsection{Rescaling and the quadratic phase}
Set
\begin{equation}\label{eq:parameters}
 \epsilon=s_j,\qquad R=2^{n-j},\qquad
 \lambda=\epsilon R,\qquad D_*=\epsilon^{e-2}\lambda=2^d .
\end{equation}
In particular $1\le D_*\le\lambda\le R$ and
$R/\lambda^2=2^{3j-n}\le1$. Rescale $x=s_jX$, $t=s_ju$.
The functions $F(X)=f_n(s_jX)$ and $G(X)=g_n(s_jX)$ have
Fourier supports in $R\supp\psi_a$ and $R\supp\phi$.
Choose $b_1,b_2\in C_c^\infty(\R\setminus\{0\})$ equal to one
on $\supp\psi_a,\supp\phi$, respectively. Denote the multipliers
$b_i(\cdot/R)$ by $P_{i,R}$. For arbitrary $L^2$ inputs define
\[
 V(F,G)(X)=\int (P_{1,R}F)(X-u)
        (P_{2,R}G)(X+au+\epsilon u^2)\rho(u)\dd u .
\]
On the rescaled inputs this equals $T_j^\gamma(f_n,g_n)(s_j X)$.
We prove an $L^2\times L^2\to L^1$ estimate for $V$ with gain
$D_*^{-\sigma_a}$, since both sides of \eqref{eq:single} acquire
the same factor $s_j^{-1}$. We first prove
\begin{equation}\label{eq:Vtwo}
 \norm{V(F,G)}_2\lesssim_a D_*^{-\sigma_a}\norm F_2\norm G_2 .
\end{equation}

The multiplier of $V$ is
\[
 b_1(\xi/R)b_2(\eta/R)\int
   e^{i[-(\xi-a\eta)u+\epsilon\eta u^2]}\rho(u)\dd u .
\]
Let $z=(\xi-a\eta)/\lambda$ and $w=\eta/R$.
Choose $C_2$ such that $|w|\le C_2$ on $\supp b_2$,
and take $\omega\in C_c^\infty(\R)$ equal to one
for $|z|\le 8C_2$.

Let $V_{\rm near}$ be the bilinear multiplier operator
with symbol
\[
 m(\xi,\eta)
 =\omega(z)b_1(\xi/R)b_2(\eta/R)
 \int e^{i[-(\xi-a\eta)u+\epsilon\eta u^2]}
 \rho(u)\dd u.
\]
On the support of $(1-\omega(z))b_2(w)\rho(u)$,
\[
 \begin{aligned}
 |-(\xi-a\eta)+2\epsilon\eta u|
 &\ge |\xi-a\eta|-4C_2\lambda\\
 &\ge \tfrac12|\xi-a\eta|
 \gtrsim \lambda,
 \end{aligned}
 \qquad |\epsilon\eta|\lesssim\lambda.
\]
Three integrations by parts give an $O(\lambda^{-3})$
bound for the multiplier of $V-V_{\rm near}$.
Since its output Fourier support is contained in
$R(\supp b_1+\supp b_2)$, Cauchy--Schwarz and
Plancherel yield
\[
 \begin{aligned}
 \norm{(V-V_{\rm near})(F,G)}_2
 &\lesssim_a R^{1/2}\lambda^{-3}
 \norm F_2\norm G_2\\
 &\lesssim_a D_*^{-\sigma_a}\norm F_2\norm G_2.
 \end{aligned}
\]
Completing the square gives the exact formula
\begin{equation}\label{eq:fresnel}
 m(\xi,\eta)=\lambda^{-1/2}
  \exp\left(-i\frac{(\xi-a\eta)^2}{4\epsilon\eta}\right)A_{j,n}(z,w),
\end{equation}
where, with $c(w)=e^{i\pi\sgn(w)/4}\sqrt{\pi/|w|}/(2\pi)$,
\[
 A_{j,n}(z,w)=\omega(z)b_1(aw+\epsilon z)b_2(w)c(w)
      \int\widehat\rho(s)e^{isz/(2w)-is^2/(4\lambda w)}\dd s .
\]
Indeed, insert Fourier inversion for $\rho$ in the quadratic
integral with a damping factor $e^{-\nu u^2}$. The Gaussian
integral equals
$\sqrt{\pi/(\nu-i\lambda w)}\exp(-(s-\lambda z)^2/(4(\nu-i\lambda w)))$.
Its modulus is $O(\lambda^{-1/2})$ on the support, so we can let
$\nu\downarrow0$. Since $|w|\asymp1$, $z$ is bounded and
$\widehat\rho$ decays rapidly, all fixed-order derivatives of
$A_{j,n}$ are uniformly bounded.

\subsection{The two phase differences}
The output Fourier transform is
\[
 \widehat{V_{\rm near}(F,G)}(\zeta)
 =\frac1{2\pi}\int
 \widehat F(\xi)\widehat G(\zeta-\xi)
 m(\xi,\zeta-\xi)\dd\xi.
\]
By Plancherel and the change of variables
$\tau=\xi-\xi_1=\eta_1-\eta$, where $(\xi_1,\eta_1)$
is the frequency pair in the conjugated factor,
we obtain
\begin{equation}\label{eq:planch}
 \begin{aligned}
 \norm{V_{\rm near}(F,G)}_2^2
 =\frac1{(2\pi)^3}\iiint&
 \widehat F(\xi)\overline{\widehat F(\xi-\tau)}
 \widehat G(\eta)\overline{\widehat G(\eta+\tau)}\\
 &\times m(\xi,\eta)
 \overline{m(\xi-\tau,\eta+\tau)}
 \dd\xi\dd\eta\dd\tau.
 \end{aligned}
\end{equation}
Both multipliers are supported where their respective frequency
differences have modulus $O_a(\lambda)$. Subtraction gives
$|(1+a)\tau|\lesssim_a\lambda$. Partition $\eta/\lambda$ by
$\sum_{l\in\Z}\theta_0(\eta/\lambda-l)=1$ with $\theta_0$ smooth
and supported on $[-1,1]$. Use local variables
\begin{equation}\label{eq:localfreq}
 \eta=\lambda(l+y),\qquad
 \xi=\lambda(al+x),\qquad \tau=\lambda v.
\end{equation}
Only $|l|\asymp\epsilon^{-1}$ occur, and $x,y,v$ belong to a
fixed bounded set depending on $a$. Indeed $x-ay=z$ and
$\epsilon(l+y)=w$. In these coordinates the phase of the product
in \eqref{eq:planch} is
\begin{equation}\label{eq:phase}
 \Psi(x,y)=\frac1{4\epsilon}\left(
  \frac{(\xi-\tau-a(\eta+\tau))^2}{\eta+\tau}
       -\frac{(\xi-a\eta)^2}{\eta}\right)
\end{equation}
for fixed $l,v$. Write $A_{v,l}(x,y)$ for the product of $\theta_0(y)$,
the amplitude in \eqref{eq:fresnel} and the conjugate of the shifted
amplitude. The second pair of normalized arguments is
$(x-ay-(1+a)v,\epsilon(l+y+v))$, so these amplitudes are smooth
with uniform bounds on the fixed box.

Choose $B=B(a)$ large enough to include $x,x-v,y,y+v,v$ throughout
the support, and set
\[
 F_l(x)=\widehat F(\lambda(al+x))\ind_{[-B,B]}(x),\qquad
 G_l(y)=\widehat G(\lambda(l+y))\ind_{[-B,B]}(y).
\]
Use $U_{v,l}(x)=F_l(x)\overline{F_l(x-v)}$ and
$Z_{v,l}(y)=G_l(y)\overline{G_l(y+v)}$. The Jacobian $\lambda^3$
and the factor $\lambda^{-1}$ from the multipliers give
\begin{equation}\label{eq:localplanch}
 \norm{V_{\rm near}(F,G)}_2^2
 \lesssim \lambda^2\sum_l\int_{|v|\le B}
 \left|\int U_{v,l}(x)(W_{v,l} Z_{v,l})(x)\dd x\right|\dd v ,
\end{equation}
where
\[
 W_{v,l}h(x)=\int e^{i\Psi(x,y)} A_{v,l}(x,y)h(y)\dd y .
\]
The windows in the first slot have centers spaced by $|a|\lambda$
and those in the second by $\lambda$. By bounded overlap and Plancherel,
\begin{equation}\label{eq:windows}
 \sum_l\norm{F_l}_2^2\lesssim_a\lambda^{-1}\norm F_2^2,\qquad
 \sum_l\norm{G_l}_2^2\lesssim_a\lambda^{-1}\norm G_2^2 .
\end{equation}

\begin{lemma}\label{lem:W}
For the phase \eqref{eq:phase} and amplitudes above, uniformly in
the contributing $l,v$,
\begin{equation}\label{eq:W}
 \norm{W_{v,l}}_{2\to2}\lesssim_a(1+D_*|v|)^{-\kappa_a},
 \qquad
 \kappa_a=\begin{cases}1/2,&a\ne-1/2,\\1/4,&a=-1/2.\end{cases}
\end{equation}
\end{lemma}
\begin{proof}
Write $W=W_{v,l}$. The kernel of $WW^*$ is
\[
 K(x,x')=\int e^{i(\Psi(x,y)-\Psi(x',y))}
      A_{v,l}(x,y)\overline{A_{v,l}(x',y)}\dd y .
\]
Introduce the independent frequency
$\widetilde\xi=\lambda(al+x')$, and set
$C=(\xi+\widetilde\xi)/2$, $Y=\eta$. Subtracting the two copies of
\eqref{eq:phase} cancels the terms linear in $a$ and gives
\begin{equation}\label{eq:diff}
 \Psi(x,y)-\Psi(x',y)
 =-\frac{\tau(\xi-\widetilde\xi)}{2\epsilon}r_C(Y),
 \qquad r_C(Y)=\frac{Y+C}{Y(Y+\tau)}.
\end{equation}
For each contributing $l$ and $|y|\le B$ we have
$|Y|\asymp|Y+\tau|\asymp R$ upon increasing $J$.
Also $C-aY=\lambda((x+x')/2-ay)=O_a(\lambda)$ throughout the
box. Differentiate at fixed $C,\tau$ using
$r_C=(Y^{-1}+CY^{-2})(1+\tau/Y)^{-1}$, then insert
$C/Y=a+O_a(\epsilon)$ and $\tau/Y=O_a(\epsilon)$. This yields
\begin{align*}
 r_C'(Y)&=-(1+2a+O_a(\epsilon))Y^{-2},\\
 r_C''(Y)&=(2+6a+O_a(\epsilon))Y^{-3},\qquad
 |r_C'''(Y)|\lesssim_a R^{-4}.
\end{align*}

Put $H=D_*|v||x-x'|$ and
$\Delta\Psi=\Psi(x,y)-\Psi(x',y)$.
Since $\partial_y=\lambda\partial_Y$, we have
\[
 |\partial_y^k\Delta\Psi|
 =\frac{\lambda^{k+2}}{2\epsilon}
 |v||x-x'|\,|r_C^{(k)}(Y)|.
\]

If $a\ne-1/2$, then, upon increasing $J$,
\[
 |\partial_y\Delta\Psi|
 \asymp_a
 \frac{\lambda^3}{\epsilon R^2}
 |v||x-x'|=H,
 \qquad
 |\partial_y^k\Delta\Psi|\lesssim_a H,
 \quad k=2,3.
\]
Two integrations by parts for $H>1$, together with
the trivial estimate for $H\le1$, give
\[
 |K(x,x')|\lesssim_a(1+H)^{-2}.
\]

If $a=-1/2$, then $2+6a=-1$ and
\[
 |\partial_y^2\Delta\Psi|
 \asymp_a
 \frac{\lambda^4}{\epsilon R^3}
 |v||x-x'|=H.
\]
The second derivative van der Corput estimate
\cite[Corollary~2.6.8]{G} for $H>1$, together with
the trivial estimate for $H\le1$, yields
\[
 |K(x,x')|\lesssim_a(1+H)^{-1/2}.
\]

Consequently,
\[
 \begin{aligned}
 &\sup_x\int |K(x,x')|\dd x'
 +\sup_{x'}\int |K(x,x')|\dd x\\
 &\qquad\lesssim_a
 \begin{cases}
 (1+D_*|v|)^{-1},&a\ne-1/2,\\
 (1+D_*|v|)^{-1/2},&a=-1/2.
 \end{cases}
 \end{aligned}
\]
Schur's test yields
\[
 \norm W_{2\to2}^2
 =\norm{WW^*}_{2\to2}
 \lesssim_a(1+D_*|v|)^{-2\kappa_a},
\]
which proves \eqref{eq:W}.
\end{proof}

\subsection{Diagonal integration and spatial localization}
\begin{proof}[Proof of Proposition~\ref{prop:single}]
In \eqref{eq:localplanch}, split the $v$-integral at
$|v|=u_0$, where $0<u_0\le1$.
For the diagonal region,
\[
 \begin{aligned}
 &\int_{|v|\le u_0}
 \left|\int U_{v,l}(x)(W_{v,l}Z_{v,l})(x)\dd x\right|
 \dd v\\
 &\qquad\lesssim_a
 \int_{|v|\le u_0}
 \norm{U_{v,l}}_1\norm{Z_{v,l}}_1\dd v\\
 &\qquad\lesssim_a
 u_0\norm{F_l}_2^2\norm{G_l}_2^2.
 \end{aligned}
\]
For the complementary region, \eqref{eq:W} and
Cauchy--Schwarz give
\[
 \begin{aligned}
 &\int_{u_0<|v|\le B}
 \left|\int U_{v,l}(x)(W_{v,l}Z_{v,l})(x)\dd x\right|
 \dd v\\
 &\qquad\lesssim_a
 (D_*u_0)^{-\kappa_a}
 \left(\int_\R\norm{U_{v,l}}_2^2\dd v\right)^{1/2}
 \left(\int_\R\norm{Z_{v,l}}_2^2\dd v\right)^{1/2}\\
 &\qquad=
 (D_*u_0)^{-\kappa_a}
 \norm{F_l}_2^2\norm{G_l}_2^2.
 \end{aligned}
\]
By \eqref{eq:windows},
\[
 \begin{aligned}
 \norm{V_{\rm near}(F,G)}_2^2
 &\lesssim_a
 [u_0+(D_*u_0)^{-\kappa_a}]
 \lambda^2\sum_l\norm{F_l}_2^2\norm{G_l}_2^2\\
 &\lesssim_a
 [u_0+(D_*u_0)^{-\kappa_a}]
 \norm F_2^2\norm G_2^2.
 \end{aligned}
\]
Taking $u_0=D_*^{-\kappa_a/(1+\kappa_a)}$ gives
\[
 \norm{V_{\rm near}(F,G)}_2
 \lesssim_a D_*^{-\sigma_a}\norm F_2\norm G_2,
 \qquad
 \sigma_a=\frac{\kappa_a}{2(1+\kappa_a)}.
\]
This proves \eqref{eq:Vtwo} after adding the far part.

Return to the full operator $V$, with the two separate projections.
For $I_k=[k,k+1)$ let $F^{[k]}=F\ind_{I_k}$, and similarly for $G$.
For offsets $i,m\in\Z$ put $N=\max(|i|,|m|)$. We claim
\begin{equation}\label{eq:spatial}
 \norm{\ind_{I_k}V(F^{[k+i]},G^{[k+m]})}_1
 \lesssim_a D_*^{-\sigma_a}(1+N)^{-4}
       \norm{F^{[k+i]}}_2\norm{G^{[k+m]}}_2 .
\end{equation}
For bounded $N$, Cauchy--Schwarz and \eqref{eq:Vtwo} give
\[
 \norm{\ind_{I_k}V(F^{[k+i]},G^{[k+m]})}_1
 \le \norm{V(F^{[k+i]},G^{[k+m]})}_2
 \lesssim_a D_*^{-\sigma_a}
 \norm{F^{[k+i]}}_2\norm{G^{[k+m]}}_2.
\]

For sufficiently large $N$, assume without loss of
generality that $|i|=N$. Then
\[
 |X-u-Y|\gtrsim N,
 \qquad X\in I_k,\quad Y\in I_{k+i},\quad |u|\le2.
\]
By Young's inequality, Cauchy--Schwarz and the
Schwartz decay of the projection kernels,
\[
 \begin{aligned}
 &\norm{\ind_{I_k}V(F^{[k+i]},G^{[k+m]})}_1\\
 &\qquad\lesssim_a
 \norm{R\check b_1(R\cdot)
 \ind_{\{|\cdot|\ge cN\}}}_1
 \norm{R\check b_2(R\cdot)}_1
 \norm{F^{[k+i]}}_2\norm{G^{[k+m]}}_2\\
 &\qquad\lesssim_{a,M}
 (RN)^{-M}
 \norm{F^{[k+i]}}_2\norm{G^{[k+m]}}_2\\
 &\qquad\lesssim_a
 D_*^{-\sigma_a}(1+N)^{-4}
 \norm{F^{[k+i]}}_2\norm{G^{[k+m]}}_2,
 \end{aligned}
\]
where we took $M=4$ and used $R\ge D_*\ge1$.
The case $|m|=N$ is analogous.

Summing first in $k$ and applying Cauchy--Schwarz, we have
\[
 \sum_{k\in\Z}
 \norm{F^{[k+i]}}_2
 \norm{G^{[k+m]}}_2
 \le \norm F_2\norm G_2.
\]
Since there are $O(1+N)$ pairs of offsets with
$\max(|i|,|m|)=N$, summing \eqref{eq:spatial} yields
\[
 \norm{V(F,G)}_1
 \lesssim_a D_*^{-\sigma_a}\norm F_2\norm G_2.
\]
The argument applies first to finite spatial decompositions.
The elementary bound
$\norm{V(F,G)}_1\lesssim_a\norm F_2\norm G_2$,
obtained by Cauchy--Schwarz for fixed $u$,
identifies the limit. Undoing the dilation proves
\eqref{eq:single}.
\end{proof}

\subsection{Summation at a fixed frequency offset}

\begin{proposition}\label{prop:high}
For $d\ge0$ an integer let
\[
 V_d(f,g)=\sum_{j=J}^U T_j^\gamma(f_{ej+d},g_{ej+d}).
\]
There exists $\theta=\theta(p,q)>0$ such that
\begin{equation}\label{eq:gain}
 \norm{V_d(f,g)}_r\lesssim 2^{-\theta\sigma_a d}\norm f_p\norm g_q
\end{equation}
uniformly in $U,d$. In particular
$\norm{\T_5}_r\lesssim\norm f_p\norm g_q$.
\end{proposition}
\begin{proof}
The map $j\mapsto ej+d$ is injective. By
Proposition~\ref{prop:single}, the triangle inequality in $L^1$,
Cauchy--Schwarz in $j$ and \eqref{eq:lp},
\begin{equation}\label{eq:end1}
 \norm{V_d(f,g)}_1\lesssim_a 2^{-\sigma_a d}\norm f_2\norm g_2.
\end{equation}
For any $(p_0,q_0,r_0)$ satisfying \eqref{eq:exponents},
we use the pointwise majorant
$|\rho_j|\lesssim s_j^{-1}\ind_{\{|t|\le2s_j\}}$.
On this support,
$|\gamma(t)|\lesssim_a s_j$ and, by \eqref{eq:trans},
$|1+\gamma'(t)|\gtrsim_a1$.
Thus Lemma~\ref{lem:avg} and \eqref{eq:lp} give
\begin{equation}\label{eq:end0}
 \norm{V_d(f,g)}_{r_0}\lesssim_{a,p_0,q_0}\norm f_{p_0}\norm g_{q_0}.
\end{equation}
Choose
\[
 0<\theta<\min\{1,2/p,2/q,2-2/p,2-2/q,2-1/r\}.
\]
Then the choices
\[
 \frac1{p_0}=\frac{1/p-\theta/2}{1-\theta},\qquad
 \frac1{q_0}=\frac{1/q-\theta/2}{1-\theta},\qquad
 \frac1{r_0}=\frac{1/r-\theta}{1-\theta}
\]
give $1<p_0,q_0<\infty$, $1/2<r_0<1$ and
$1/r_0=1/p_0+1/q_0$.

We include the interpolation argument for quasi-normed outputs.
Take simple functions of finite support with $\norm f_p=\norm g_q=1$.
On $0\le\Re z\le1$ put
\[
 f_z=\frac f{|f|}|f|^{p((1-z)/p_0+z/2)},\qquad
 g_z=\frac g{|g|}|g|^{q((1-z)/q_0+z/2)},
\]
with value zero on the respective zero sets. Then
\[
 f_\theta=f,\qquad g_\theta=g,
\]
and, for every $t\in\R$,
\[
 \begin{aligned}
 \norm{f_{it}}_{p_0}
 &=\norm{g_{it}}_{q_0}=1,\\
 \norm{f_{1+it}}_2
 &=\norm{g_{1+it}}_2=1.
 \end{aligned}
\]
For almost every $x$, $Q_x(z)=V_d(f_z,g_z)(x)$
is a finite sum of exponentials, hence analytic
and bounded on the strip.
Let $\mu_0,\mu_1$ be the normalized harmonic measures
on the boundary lines at $\theta$.
By subharmonicity, for $\nu>0$,
\[
 \begin{aligned}
 \log(|Q_x(\theta)|+\nu)
 &\le (1-\theta)\int
 \log(|Q_x(it)|+\nu)\dd\mu_0(t)\\
 &\quad+\theta\int
 \log(|Q_x(1+it)|+\nu)\dd\mu_1(t).
 \end{aligned}
\]
Jensen's inequality and $\nu\downarrow0$ yield
\[
 |Q_x(\theta)|^r\le
 \left(\int |Q_x(it)|^{r_0}\dd\mu_0(t)\right)^{r(1-\theta)/r_0}
 \left(\int |Q_x(1+it)|\dd\mu_1(t)\right)^{r\theta}.
\]
For $\nu>0$ the submean inequality follows by mapping the strip
to the disk with $\theta$ at its center and taking radial limits
of a bounded function. Since $r(1-\theta)/r_0+r\theta=1$,
H\"older's inequality and Tonelli's theorem yield
\[
 \begin{aligned}
 \norm{V_d(f,g)}_r^r
 &\le
 \left(
 \int\norm{V_d(f_{it},g_{it})}_{r_0}^{r_0}
 \dd\mu_0(t)
 \right)^{r(1-\theta)/r_0}\\
 &\qquad\times
 \left(
 \int\norm{V_d(f_{1+it},g_{1+it})}_1
 \dd\mu_1(t)
 \right)^{r\theta}\\
 &\lesssim 2^{-r\theta\sigma_a d},
 \end{aligned}
\]
by \eqref{eq:end0} and \eqref{eq:end1}.
Taking the $r$th root proves \eqref{eq:gain}.

For Schwartz inputs, choose simple functions
$f_k\to f$ in $L^p\cap L^2$ and
$g_k\to g$ in $L^q\cap L^2$.
By \eqref{eq:end1},
\[
 \begin{aligned}
 &\norm{V_d(f_k,g_k)-V_d(f,g)}_1\\
 &\quad\lesssim_a 2^{-\sigma_a d}
 \big(
 \norm{f_k-f}_2\norm{g_k}_2
 +\norm f_2\norm{g_k-g}_2
 \big)
 \longrightarrow0.
 \end{aligned}
\]
Fatou's lemma extends \eqref{eq:gain} to Schwartz inputs.

Since \eqref{eq:gain} holds for any subset of the
finite $j$ range, we have
\[
 \begin{aligned}
 &\left\|
 \sum_{j=J}^U
 \sum_{\substack{n\ge ej\\ |n|\le N}}
 T_j^\gamma(f_n,g_n)
 \right\|_r^r\\
 &\quad\le
 \sum_{d\ge0}
 \left\|
 \sum_{\substack{J\le j\le U\\ |ej+d|\le N}}
 T_j^\gamma(f_{ej+d},g_{ej+d})
 \right\|_r^r\\
 &\quad\lesssim
 \sum_{d\ge0}2^{-r\theta\sigma_a d}
 \norm f_p^r\norm g_q^r\\
 &\quad\lesssim\norm f_p^r\norm g_q^r.
 \end{aligned}
\]
Letting $N\to\infty$ as in \eqref{eq:six} gives
\[
 \norm{\T_5}_r\lesssim\norm f_p\norm g_q.
\]
\end{proof}

\section{Completion of the proof}\label{sec:finish}

\begin{proof}[Proof of Theorem~\ref{thm:main}]
Combining \eqref{eq:six}, \eqref{eq:signed} and
Propositions~\ref{prop:perturb} and~\ref{prop:high}
proves \eqref{eq:goal}.
For $J\le L\le U$,
\[
 \Big\|\sum_{j=L}^U T_j^\gamma(f,g)\Big\|_r^r
 \le
 \Big\|\sum_{j=J}^U T_j^\gamma(f,g)\Big\|_r^r
 +
 \Big\|\sum_{j=J}^{L-1} T_j^\gamma(f,g)\Big\|_r^r.
\]
Together with Proposition~\ref{prop:outer}, this gives
\begin{equation}\label{eq:all}
 \sup_{L\le U}
 \Big\|\sum_{j=L}^U T_j^\gamma(f,g)\Big\|_r
 \lesssim (1+\bb)\norm f_p\norm g_q.
\end{equation}

\smallskip
\emph{Symmetric truncations.}
For $h>0$, choose $k_h$ such that
$s_{k_h}\le h<2s_{k_h}$ and set
\[
 E_h(t)=
 \frac{\ind_{\{|t|<h\}}-\chi(t/s_{k_h})}{t}.
\]
Then
\[
 |E_h(t)|
 \le s_{k_h}^{-1}
 \ind_{\{s_{k_h}\le |t|\le 2s_{k_h}\}}.
\]
By \eqref{eq:tel},
\[
 \frac{\ind_{\{\delta<|t|<A\}}}{t}
 =
 \sum_{j=k_A}^{k_\delta-1}\rho_j(t)
 +E_A(t)-E_\delta(t)
 \quad\text{a.e.},
\]
where an empty sum is understood to be zero.
By Lemma~\ref{lem:avg} and \eqref{eq:trans}
for $k_h\ge J$, and Proposition~\ref{prop:outer}
otherwise,
\[
 \Big\|\int f(x-t)g(x+\gamma(t))
 E_h(t)\dd t\Big\|_r
 \lesssim \norm f_p\norm g_q.
\]
Together with \eqref{eq:all}, this proves
\eqref{eq:hard} for $b=1$.

For each fixed truncation, the same positive estimates
and a finite annular cover give absolute integrability
in $t$ for almost every $x$ and continuity from
$L^p\times L^q$ to $L^r$.
Density and \eqref{eq:scale} yield \eqref{eq:hard}
for all $b\ne0$.

\smallskip
\emph{The principal value.}
For Schwartz inputs, the mean value theorem and
\[
 1+|x|+|t|
 \lesssim_{a,b}
 1+|x-t|+|x+at+bt^2|
\]
give
\[
\begin{aligned}
 &\int_{|t|\le1}
 \frac{|f(x-t)g(x+at+bt^2)-f(x)g(x)|}{|t|}
 \dd t\\
 &\quad+
 \int_{|t|>1}
 \frac{|f(x-t)g(x+at+bt^2)|}{|t|}
 \dd t
 \lesssim_{a,b,f,g,M}(1+|x|)^{1-M}.
\end{aligned}
\]
Taking $M>1+1/r$, dominated convergence gives
pointwise and $L^r$ convergence.
Passing to the limit in \eqref{eq:hard} yields
the upper bound in \eqref{eq:main}.

By completeness of $L^r$ under the metric
$\norm{u-v}_r^r$, $H_{a,b}$ extends uniquely.
For Schwartz approximants $f_0,g_0$, bilinearity
and \eqref{eq:hard} give
\[
\begin{aligned}
 &\limsup_{\substack{\delta\downarrow0\\A\uparrow\infty}}
 \norm{H_{a,b}^{\delta,A}(f,g)-H_{a,b}(f,g)}_r^r\\
 &\qquad\lesssim (1+\bb)^r
 \big(
 \norm{f-f_0}_p^r\norm g_q^r
 +\norm{f_0}_p^r\norm{g-g_0}_q^r
 \big).
\end{aligned}
\]
Letting $f_0\to f$ in $L^p$ and $g_0\to g$ in $L^q$
proves the asserted convergence.

\smallskip
\emph{Necessity.}
Suppose that $\op{H_{a,b}}<\infty$ for some $b\ne0$.
By \eqref{eq:scale},
\[
 \op{H_{a,b'}}=\op{H_{a,b}},
 \qquad b'\ne0.
\]
For Schwartz inputs, subtraction at zero on $|t|\le1$
and the majorant $\norm g_\infty |f(x-t)|/|t|$
on $|t|>1$ give, by dominated convergence,
\[
 H_{a,b'}(f,g)(x)\longrightarrow B_a(f,g)(x)
 \qquad (b'\to0).
\]
Fatou's lemma yields
\[
 \norm{B_a(f,g)}_r^r
 \le \liminf_{b'\to0}\norm{H_{a,b'}(f,g)}_r^r
 \le \op{H_{a,b}}^r\norm f_p^r\norm g_q^r.
\]
Hence $\bb\le\op{H_{a,b}}$.
\end{proof}

\medskip
\noindent\textbf{Declaration of AI use.}
ChatGPT was used to assist with the development
of proofs and the preparation of the manuscript.The author takes full responsibility for the mathematical arguments and the final content of the manuscript.

\end{document}